\documentclass[11pt,letterpaper,reqno]{amsart}

\usepackage[T1]{fontenc}
\usepackage{float}
\usepackage{lmodern,amssymb,bbm,microtype,tikz}
\usetikzlibrary{calc}
\usepackage[margin=1in]{geometry}
\usepackage[hidelinks]{hyperref}
\hypersetup{pdftitle={Pyramidal growth and monomial dilations},
  pdfauthor={Adiprasito, Korshunov}}
\newtheorem{theorem}{Theorem}[section]
\newtheorem{lemma}[theorem]{Lemma}
\newtheorem{proposition}[theorem]{Proposition}
\newtheorem{corollary}[theorem]{Corollary}
\numberwithin{equation}{section}
\numberwithin{figure}{section}

\DeclareMathOperator{\aff}{aff}
\DeclareMathOperator{\inter}{int}
\DeclareMathOperator{\GL}{GL}
\definecolor{darkblue}{rgb}{0,0,0.7}
\newcommand{\defn}[1]{\emph{\color{darkblue}#1}}
\newcommand{\hull}[1]{\langle #1\rangle}
\newcommand{\el}{\mathrel{\prec_{\!\Delta}}}
\newcommand{\grow}{\mathrel{\leq_{\!\Delta}}}
\newcommand{\R}{\mathbb R}
\newcommand{\Q}{\mathbb Q}
\newcommand{\RR}{\mathcal R}
\newcommand{\AR}{\mathcal A}
\newcommand{\BR}{\mathcal B}
\newcommand{\TR}{\mathcal T}
\newcommand{\IR}{\mathcal I}
\newcommand{\JR}{\mathcal J}
\newcommand{\topic}[1]{\par\smallskip\noindent\textbf{#1}\enspace}
\title{Pyramidal growth}
\author{Karim Adiprasito}
\author{Dmitrii Korshunov}
\address[Karim Adiprasito and Dmitrii Korshunov]{Sorbonne Universit\'e and Universit\'e Paris Cit\'e,
CNRS, IMJ-PRG, F-75005 Paris, France}
\thanks{Both authors were supported by the European Research Council under
Horizon Europe, grant no.~101045750 (HodgeGeoComb).}
\date{\today}
\begin{document}
\begin{abstract}
Can a polytope be grown from any polytope inside it, attaching one pyramid at a
time? We prove that it can, in finitely many steps and over the field of
definition. This disproves a conjecture of Gubeladze on pyramidal growth, and
proves his conjecture on quasi-pyramidal growth.
Among the further consequences are the following:
\begin{itemize}
\item The attachments present the universal valuation group, so that
monotonicity can be tested on pyramids and their bases.
\item Every triangulation of the smaller polytope extends to the larger one,
with only pairs as new minimal nonfaces, and keeping prescribed regular heights.
\item A rational chain filters reduced toric $K$-theory by contributions
supported on the crossed divisors. Over $\Q$, the primitive facet heights give a
uniform dilation bound for reduced $K_1$, sharp on $xy=z^r$.
\item Projective modules descend along each attachment, which gives a new proof of
Anderson's conjecture.
\item Degenerating the monoid algebra at each attachment proves Hochster's
Cohen--Macaulay theorem.
\end{itemize}
We also reprove Gubeladze's dilation theorem using pro-descent, and observe that
adding one generator at a time proves Anderson's conjecture even without pyramidal
growth.
\end{abstract}
\maketitle
\thispagestyle{plain}

\begin{figure}[h!t]
\centering
\includegraphics[width=0.8\textwidth]{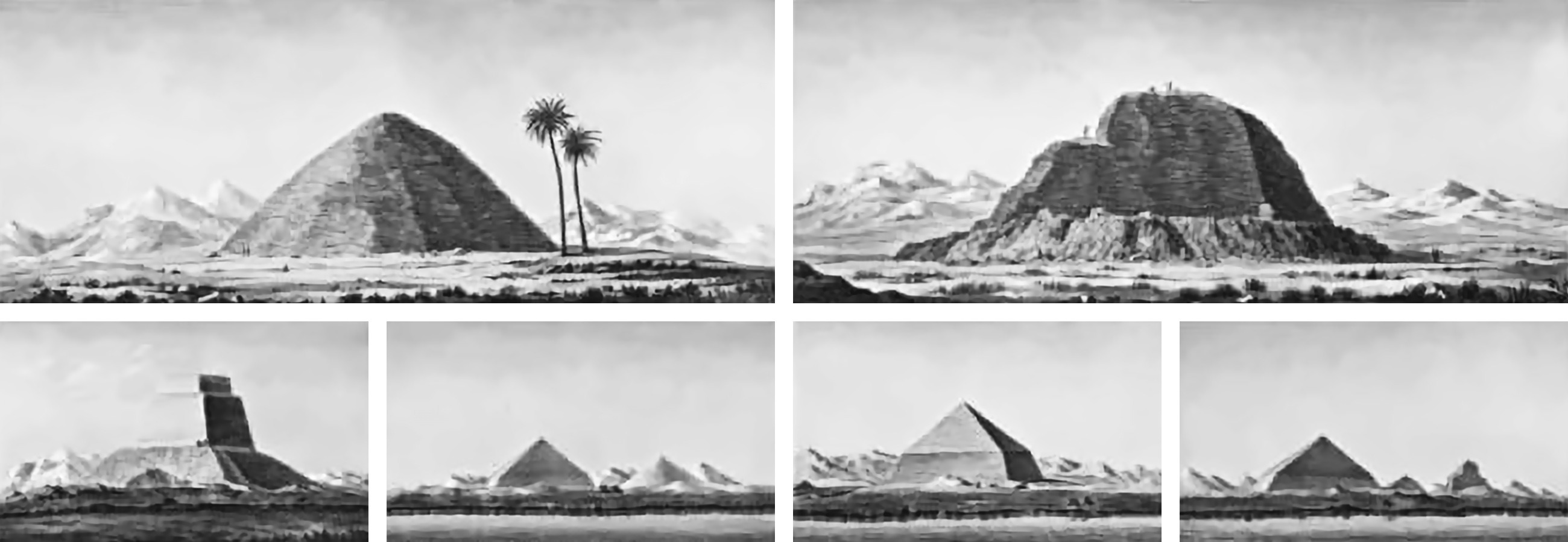}
\caption{\emph{Vue de deux pyramides en briques à l'est de Fayoum. Pyramides de Meydouneh. Pyramides d'El-Metanyeh. Pyramides de Saqqârah.}, engraved by Daudet for the \emph{Description de
l'\'Egypte; Recueil des observations et des recherches qui ont été faites en Égypte pendant l'expédition de l'Armée française, publié par les ordres de Sa Majesté l’Empereur Napoléon le Grand} (Antiquit\'es IV, 1817, plate 72; views rearranged). Bottom left is Meidum. Studying it in 1843, Lepsius concluded that pyramids grow, layer by layer, for as long as the king lives, so that one could in principle count the years of his reign
like the rings of a tree \cite[Letter~VII]{lepsius}. Petrie rejected this
\cite[\S\S122--124]{petrie}, only to find in his own excavation that Meidum, at least,
had indeed grown from a flat-topped tomb, one coat at a time \cite[\S8]{medum}.
Finally, Borchardt proved that it was built in three stages
\cite{borchardt}. Digitally enhanced.}\label{fig:fayoum}
\end{figure}

\section{Introduction}\label{sec:intro}
Can a polytope be grown from any polytope inside it, one pyramid at a time?
Gubeladze showed that it can in dimension at most three, and in every dimension
after a transfinite completion \cite[Theorems~A and~B]{growth}, but conjectured
that finitely many steps do not suffice in dimension four
\cite[Conjecture~4.4(a)]{normal}. We disprove this: finitely many steps always
suffice.

Let us make this precise. All polytopes are nonempty, and we write
$\hull{X,Y,\ldots}$ for the convex hull of the indicated points and sets. Consider
polytopes $P\subset Q$ such that $Q$ is the union of $P$ and a pyramid that meets
$P$ exactly in its base. We then write $P\el Q$, and call this an \defn{elementary
attachment}; these are the pyramidal extensions of
\cite[Definition~1.1]{growth}. In other words, $Q=\hull{P,q}$ for the apex $q$ of
the pyramid, and either $q$ lies outside of $\aff P$, in which case the
\defn{base} is $P$ itself, or $q$ lies in $\aff P$ and \defn{sees} exactly one
facet of $P$, that is, lies strictly beyond exactly one facet hyperplane, in which
case the base is this facet \cite[Lecture~2]{ziegler}. Finally, we write $P\grow
Q$ if a finite, possibly empty, chain of elementary attachments leads from $P$ to
$Q$.

\begin{theorem}\label{thm:main}
If $X\subseteq Y$ are polytopes, then $X\grow Y$. If, moreover, the vertices of
$X$ and $Y$ have coordinates in a subfield $\mathbbm{k}\subseteq\R$, then all
intermediate vertices can be chosen over $\mathbbm{k}$.
\end{theorem}

Gubeladze also considered \defn{quasi-pyramidal growth}, in which the pyramid
may be attached to a smaller polytope than the one reached so far
\cite[Definition~4.2]{normal}, and conjectured that it is the inclusion order,
with vanishing quasi-pyramidal defect. This now follows.

\begin{corollary}\label{cor:quasi}
In every dimension, quasi-pyramidal growth is the inclusion order, and the
quasi-pyramidal defect of any two nested polytopes is zero. In other words,
\cite[Conjecture~4.4(b)]{normal} holds.
\end{corollary}
\begin{proof}
By \cite[Theorem~4.3(c)]{normal}, both statements hold in dimension $d+1$ as soon
as pyramidal growth is the inclusion order in dimension $d$, and the latter is
Theorem~\ref{thm:main}.
\end{proof}

Gubeladze observed that a single real apex over a rational polytope can be made
rational without changing the combinatorial type, and asked whether rational
realizability persists along chains \cite[p.~4]{growth}. Alas, it does
not.

\begin{corollary}\label{cor:realizations}
In the real pyramidal order there is an elementary attachment $P\el Q$ of
$4$-polytopes such that the combinatorial type of $P$ admits a rational
realization, and that of $Q$ does not.
\end{corollary}
\begin{proof}
Grow a $4$-polytope of nonrational type \cite{realizations} from a rational
simplex inside it, and take the first step at which rational realizability is
lost.
\end{proof}

The proof of Theorem~\ref{thm:main} is elementary, and essentially contained in
Figure~\ref{fig:lift}: to add a point, we cut along the hyperplane of a facet that
it sees, grow the section using induction on the dimension, and drag the rest of
the polytope along. For the applications, we study the algebra of a single
attachment, as suggested by Gubeladze's pyramidal descent \cite[\S5]{gubhigher}.
In particular, we obtain a new proof of Anderson's conjecture, first proved by
Gubeladze \cite{gubanderson}, that finitely generated projective modules over normal
monoid algebras are free (Section~\ref{sec:anderson}): they descend along the finite
chain of Theorem~\ref{thm:main}. The descent step, a short blow-up argument, only
uses that a single ray is added. Hence we can also add the generators of the cone one
at a time, which gives a second proof that needs neither Theorem~\ref{thm:main} nor
pyramidal descent.

\section{Growing a polytope}\label{sec:growth}
Let us prove Theorem~\ref{thm:main}. We use induction on $d=\dim Y$, the case
$d=0$ being trivial. We first notice that we may perform an attachment in the
presence of a bystander.

\begin{figure}[H]
  \centering
  \includegraphics[width=0.45\textwidth]{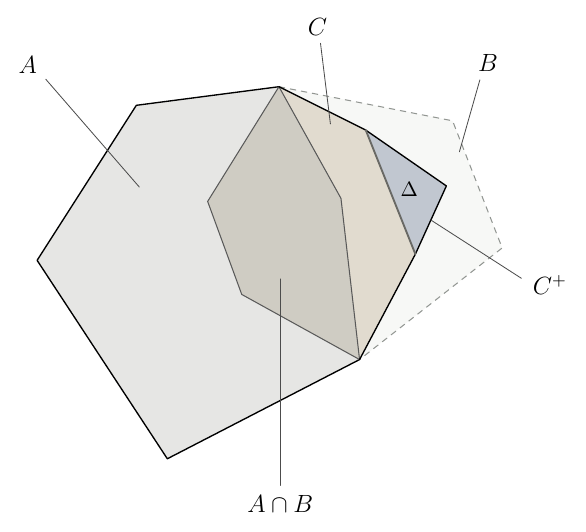}
  \caption{Gluing a pyramidal attachment (Lemma~2.1).
    The same pyramid $\Delta$ is attached to $C$ and to $A\cup C$.}
  \label{fig:gluing}
\end{figure}

\begin{lemma}[gluing]\label{lem:glue}
Consider polytopes $A$ and $B$ whose union is convex, and an attachment $C\el
C^+$ with $A\cap B\subseteq C$ and $C^+\subseteq B$. Then $A\cup C$ and  $A\cup C^+$ are convex and $A\cup C\el A\cup C^+$,
with the same pyramid attached.
\end{lemma}

\begin{proof}
A segment from $A$ to $C$ leaves $A$ in a point of $A\cap B\subseteq C$. Hence
$A\cup C$ is convex, and so is $A\cup C^+$. Moreover, the pyramid lies in $B$, so
that it meets $A$ only in $C$, and hence $A\cup C$ exactly in its base. For illustration, see Figure \ref{fig:gluing}
\end{proof}

\begin{lemma}[lifting]\label{lem:lift}
Consider polytopes $X\subseteq Y$ of dimension $d-1$ in a hyperplane $L$ of a
$d$-space, and a finite set $U$ in one of the open halfspaces bounded by $L$. Then
$\hull{U,X}\grow\hull{U,Y}$.
\end{lemma}

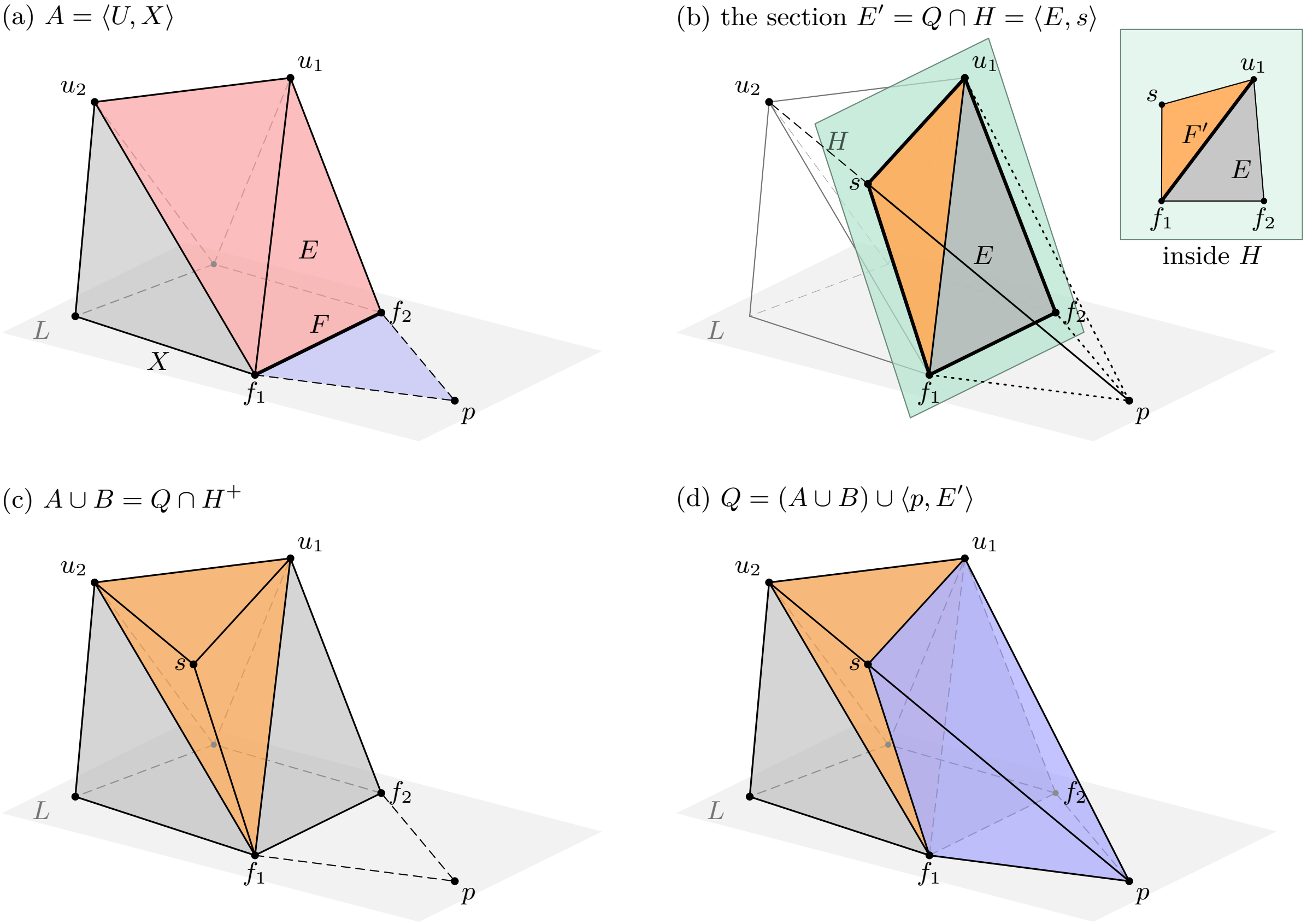
\begin{figure}[tbp]
\centering
\colorlet{liftB}{orange!65}
\colorlet{liftC}{blue!35}
\colorlet{liftH}{green!30!teal!30}
\colorlet{liftsee}{red!35}
\newcommand{\liftvertices}{%
  \coordinate (f1) at (1,-1,0);%
  \coordinate (f2) at (1,1,0);%
  \coordinate (g1) at (-1,1.1,0);%
  \coordinate (g2) at (-1.25,-0.75,0);%
  \coordinate (u1) at (0.1,0.8,2.2);%
  \coordinate (u2) at (-0.7,-1.2,2.4);%
  \coordinate (p) at (2.9,-0.45,0);%
  \coordinate (s) at (0.288,-0.994,1.742);%
}
\begin{tabular}{@{}c@{\hspace{4mm}}c@{}}
\begin{tikzpicture}[x={(1.0517cm,-0.2738cm)}, y={(0.7641cm,0.3769cm)}, z={(0.0000cm,1.2137cm)}, line join=round, line cap=round, font=\footnotesize]
  \useasboundingbox (-2.826cm,-1.505cm) rectangle (4.938cm,3.874cm);
  \liftvertices
  \fill[black!5] (-1.550,-1.500,0.000) -- (3.250,-1.500,0.000) -- (3.250,1.400,0.000) -- (-1.550,1.400,0.000) -- cycle;
  \node[black!55] at (-1.3,-1.22,0) {$L$};
  \fill[liftC, fill opacity=0.45] (f1) -- (p) -- (f2) -- cycle;
  \draw[densely dashed, thin] (f1) -- (p) -- (f2);
  \fill[black!30, fill opacity=0.15] (g2) -- (f1) -- (f2) -- (g1) -- cycle;
  \fill[black!30, fill opacity=0.15] (f2) -- (g1) -- (u1) -- cycle;
  \fill[black!30, fill opacity=0.15] (g1) -- (u1) -- (u2) -- cycle;
  \fill[black!30, fill opacity=0.15] (g1) -- (g2) -- (u2) -- cycle;
  \draw[densely dashed, thin, black!55] (f2)--(g1) (g1)--(g2) (g1)--(u1) (g1)--(u2);
  \fill[liftsee, fill opacity=0.7] (f1) -- (f2) -- (u1) -- cycle;
  \fill[black!30, fill opacity=0.4] (g2) -- (f1) -- (u2) -- cycle;
  \fill[liftsee, fill opacity=0.7] (f1) -- (u1) -- (u2) -- cycle;
  \draw[semithick] (f1)--(f2) (f1)--(g2) (f1)--(u1) (f1)--(u2) (f2)--(u1) (g2)--(u2) (u1)--(u2);
  \draw[very thick] (f1) -- (f2);
  \fill (f1) circle (1.35pt);
  \fill (f2) circle (1.35pt);
  \fill[black!45] (g1) circle (1.05pt);
  \fill (g2) circle (1.35pt);
  \fill (u1) circle (1.35pt);
  \fill (u2) circle (1.35pt);
  \fill (p) circle (1.35pt);
  \node[above right, inner sep=2.2pt] at (u1) {$u_1$};
  \node[above left, inner sep=2.2pt] at (u2) {$u_2$};
  \node[below, inner sep=2.2pt] at (f1) {$f_1$};
  \node[right, inner sep=2.2pt] at (f2) {$f_2$};
  \node[below right, inner sep=2.2pt] at (p) {$p$};
  \node[below left, inner sep=1pt] at ($(g2)!0.55!(f1)$) {$X$};
  \node at ($(f1)!0.62!(f2)$) [above left, inner sep=1pt] {$F$};
  \node at (barycentric cs:f1=1,f2=1,u1=1.1) {$E$};
  \node[anchor=north west, inner sep=1pt] at (-2.826cm,3.874cm) {(a) $A=\hull{U,X}$};
\end{tikzpicture}&
\begin{tikzpicture}[x={(1.0517cm,-0.2738cm)}, y={(0.7641cm,0.3769cm)}, z={(0.0000cm,1.2137cm)}, line join=round, line cap=round, font=\footnotesize]
  \useasboundingbox (-2.826cm,-1.505cm) rectangle (4.938cm,3.874cm);
  \liftvertices
  \fill[black!5] (-1.550,-1.500,0.000) -- (3.250,-1.500,0.000) -- (3.250,1.400,0.000) -- (-1.550,1.400,0.000) -- cycle;
  \node[black!55] at (-1.3,-1.22,0) {$L$};
  \draw[densely dashed, very thin, black!40] (f2)--(g1) (g1)--(g2) (g1)--(u1) (g1)--(u2);
  \draw[thin, black!55] (f1)--(f2) (f1)--(g2) (f1)--(u1) (f1)--(u2) (f2)--(u1) (g2)--(u2) (u1)--(u2);
  \fill[liftH, fill opacity=0.7] (1.108,-1.450,-0.264) -- (1.108,1.300,-0.264) -- (0.010,1.300,2.420) -- (0.010,-1.450,2.420) -- cycle;
  \draw[liftH!60!black, thin] (1.108,-1.450,-0.264) -- (1.108,1.300,-0.264) -- (0.010,1.300,2.420) -- (0.010,-1.450,2.420) -- cycle;
  \fill[black!30, fill opacity=0.75] (f1) -- (f2) -- (u1) -- cycle;
  \fill[liftB, fill opacity=0.9] (f1) -- (u1) -- (s) -- cycle;
  \draw[semithick, dotted] (f1) -- (p) -- (f2) (p) -- (u1);
  \draw[densely dashed, thin] (s) -- (u2);
  \draw[semithick] (p) -- (s);
  \draw[very thick] (f1) -- (f2) -- (u1) -- (s) -- cycle;
  \draw[semithick] (f1) -- (u1);
  \fill (f1) circle (1.35pt);
  \fill (f2) circle (1.35pt);
  \fill (u1) circle (1.35pt);
  \fill (u2) circle (1.35pt);
  \fill (p) circle (1.35pt);
  \fill (s) circle (1.35pt);
  \node[above right, inner sep=2.2pt] at (u1) {$u_1$};
  \node[above left, inner sep=2.2pt] at (u2) {$u_2$};
  \node[below, inner sep=2.2pt] at (f1) {$f_1$};
  \node[right, inner sep=2.2pt] at (f2) {$f_2$};
  \node[below right, inner sep=2.2pt] at (p) {$p$};
  \node[left, inner sep=2.2pt] at (s) {$s$};
  \node at (barycentric cs:f1=1,f2=1,u1=1) {$E$};
  \node[liftH!35!black] at (0.100,-1.220,2.200) {$H$};
  \begin{scope}[shift={(3.718cm,1.454cm)}, x={(0.62cm,0cm)}, y={(0cm,0.62cm)}]
    \draw[liftH!60!black, fill=liftH!35] (-1.8,-0.75) rectangle (1.75,3.35);
    \coordinate (f12) at (-1.000,0.000);
    \coordinate (f22) at (1.000,0.000);
    \coordinate (u12) at (0.800,2.377);
    \coordinate (s2) at (-0.994,1.882);
    \fill[black!22] (f12) -- (f22) -- (u12) -- cycle;
    \fill[liftB!90] (f12) -- (u12) -- (s2) -- cycle;
    \draw[thin] (f12) -- (f22) -- (u12) -- (s2) -- cycle;
    \draw[very thick] (f12) -- (u12);
    \foreach \v in {f12,f22,u12,s2} \fill (\v) circle (1.1pt);
    \node at (0.55,0.62) {$E$};
    \node[left, inner sep=1pt] at ($(f12)!0.56!(u12)$) {$F'$};
    \node[above left, inner sep=1pt] at (s2) {$s$};
    \node[below, inner sep=2pt] at (f12) {$f_1$};
    \node[below, inner sep=2pt] at (f22) {$f_2$};
    \node[above, inner sep=2pt] at (u12) {$u_1$};
    \node[below, inner sep=2pt] at (0,-0.75) {inside $H$};
  \end{scope}
  \node[anchor=north west, inner sep=1pt] at (-2.826cm,3.874cm) {(b) the section $E'=Q\cap H=\hull{E,s}$};
\end{tikzpicture}\\[3mm]
\begin{tikzpicture}[x={(1.0517cm,-0.2738cm)}, y={(0.7641cm,0.3769cm)}, z={(0.0000cm,1.2137cm)}, line join=round, line cap=round, font=\footnotesize]
  \useasboundingbox (-2.826cm,-1.505cm) rectangle (4.938cm,3.874cm);
  \liftvertices
  \fill[black!5] (-1.550,-1.500,0.000) -- (3.250,-1.500,0.000) -- (3.250,1.400,0.000) -- (-1.550,1.400,0.000) -- cycle;
  \node[black!55] at (-1.3,-1.22,0) {$L$};
  \draw[densely dashed, thin] (f1) -- (p) -- (f2);
  \fill[black!30, fill opacity=0.18] (g2) -- (f1) -- (f2) -- (g1) -- cycle;
  \fill[black!30, fill opacity=0.18] (f2) -- (g1) -- (u1) -- cycle;
  \fill[black!30, fill opacity=0.18] (g1) -- (u1) -- (u2) -- cycle;
  \fill[black!30, fill opacity=0.18] (g1) -- (g2) -- (u2) -- cycle;
  \fill[black!30, fill opacity=0.22] (f1) -- (u1) -- (u2) -- cycle;
  \draw[densely dashed, thin, black!55] (f2)--(g1) (g1)--(g2) (g1)--(u1) (g1)--(u2);
  \fill[black!30, fill opacity=0.45] (f1) -- (f2) -- (u1) -- cycle;
  \fill[black!30, fill opacity=0.45] (g2) -- (f1) -- (u2) -- cycle;
  \fill[liftB, fill opacity=0.75] (f1) -- (s) -- (u2) -- cycle;
  \fill[liftB, fill opacity=0.75] (s) -- (u1) -- (u2) -- cycle;
  \fill[liftB, fill opacity=0.75] (f1) -- (u1) -- (s) -- cycle;
  \draw[semithick] (f1)--(f2) (f1)--(g2) (f1)--(s) (f1)--(u1) (f1)--(u2) (f2)--(u1) (g2)--(u2) (s)--(u1) (s)--(u2) (u1)--(u2);
  \fill (f1) circle (1.35pt);
  \fill (f2) circle (1.35pt);
  \fill[black!45] (g1) circle (1.05pt);
  \fill (g2) circle (1.35pt);
  \fill (u1) circle (1.35pt);
  \fill (u2) circle (1.35pt);
  \fill (p) circle (1.35pt);
  \fill (s) circle (1.35pt);
  \node[above right, inner sep=2.2pt] at (u1) {$u_1$};
  \node[above left, inner sep=2.2pt] at (u2) {$u_2$};
  \node[below, inner sep=2.2pt] at (f1) {$f_1$};
  \node[right, inner sep=2.2pt] at (f2) {$f_2$};
  \node[below right, inner sep=2.2pt] at (p) {$p$};
  \node[left, inner sep=2.2pt] at (s) {$s$};
  \node[anchor=north west, inner sep=1pt] at (-2.826cm,3.874cm) {(c) $A\cup B=Q\cap H^+$};
\end{tikzpicture}&
\begin{tikzpicture}[x={(1.0517cm,-0.2738cm)}, y={(0.7641cm,0.3769cm)}, z={(0.0000cm,1.2137cm)}, line join=round, line cap=round, font=\footnotesize]
  \useasboundingbox (-2.826cm,-1.505cm) rectangle (4.938cm,3.874cm);
  \liftvertices
  \fill[black!5] (-1.550,-1.500,0.000) -- (3.250,-1.500,0.000) -- (3.250,1.400,0.000) -- (-1.550,1.400,0.000) -- cycle;
  \node[black!55] at (-1.3,-1.22,0) {$L$};
  \fill[black!30, fill opacity=0.18] (g2) -- (f1) -- (f2) -- (g1) -- cycle;
  \fill[black!30, fill opacity=0.18] (f2) -- (g1) -- (u1) -- cycle;
  \fill[black!30, fill opacity=0.18] (g1) -- (u1) -- (u2) -- cycle;
  \fill[black!30, fill opacity=0.18] (g1) -- (g2) -- (u2) -- cycle;
  \fill[liftC, fill opacity=0.18] (p) -- (f1) -- (f2) -- cycle;
  \fill[liftC, fill opacity=0.18] (p) -- (f2) -- (u1) -- cycle;
  \fill[black!30, fill opacity=0.22] (f1) -- (f2) -- (u1) -- cycle;
  \fill[black!30, fill opacity=0.22] (f1) -- (u1) -- (u2) -- cycle;
  \fill[liftB, fill opacity=0.22] (f1) -- (u1) -- (s) -- cycle;
  \fill[liftC, fill opacity=0.22] (f1) -- (f2) -- (u1) -- (s) -- cycle;
  \draw[densely dashed, thin, black!55] (f1)--(f2) (f1)--(u1) (f2)--(g1) (f2)--(p) (f2)--(u1) (g1)--(g2) (g1)--(u1) (g1)--(u2);
  \fill[black!30, fill opacity=0.45] (g2) -- (f1) -- (u2) -- cycle;
  \fill[liftB, fill opacity=0.75] (f1) -- (s) -- (u2) -- cycle;
  \fill[liftB, fill opacity=0.75] (s) -- (u1) -- (u2) -- cycle;
  \fill[liftC, fill opacity=0.6] (p) -- (u1) -- (s) -- cycle;
  \fill[liftC, fill opacity=0.6] (p) -- (s) -- (f1) -- cycle;
  \draw[semithick] (f1)--(g2) (f1)--(p) (f1)--(s) (f1)--(u2) (g2)--(u2) (p)--(s) (p)--(u1) (s)--(u1) (s)--(u2) (u1)--(u2);
  \fill (f1) circle (1.35pt);
  \fill[black!45] (f2) circle (1.05pt);
  \fill[black!45] (g1) circle (1.05pt);
  \fill (g2) circle (1.35pt);
  \fill (u1) circle (1.35pt);
  \fill (u2) circle (1.35pt);
  \fill (p) circle (1.35pt);
  \fill (s) circle (1.35pt);
  \node[above right, inner sep=2.2pt] at (u1) {$u_1$};
  \node[above left, inner sep=2.2pt] at (u2) {$u_2$};
  \node[below, inner sep=2.2pt] at (f1) {$f_1$};
  \node[right, inner sep=2.2pt] at (f2) {$f_2$};
  \node[below right, inner sep=2.2pt] at (p) {$p$};
  \node[left, inner sep=2.2pt] at (s) {$s$};
  \node[anchor=north west, inner sep=1pt] at (-2.826cm,3.874cm) {(d) $Q=(A\cup B)\cup\hull{p,E'}$};
\end{tikzpicture}
\end{tabular}
\caption{Growing $A=\hull{U,X}$ into $Q=\hull{U,X,p}$ for $d=3$ and
$U=\{u_1,u_2\}$. (a)~In the plane $L$, the point $p$ sees only the edge
$F=[f_1,f_2]$ of $X$. However, it sees two facets of $A$ (red), so that we cannot
simply attach it. (b)~The plane $H$ of the facet $E=\hull{F,u_1}$ cuts $Q$ in
$E'=\hull{E,s}$, where $s=[p,u_2]\cap H$. Inside $H$, we attach $s$ along
$F'=[f_1,u_1]$. (c)~Dragging $u_2$ along, we attach the tetrahedron
$\hull{F',u_2,s}$ to $A$. (d)~Finally, we attach the pyramid $\hull{p,E'}$ along
$E'$.}
\label{fig:lift}
\end{figure}

\begin{proof}
We have $X\grow Y$ by induction on the dimension, so that we may assume that
$Y=\hull{X,p}$ is an attachment along a facet $F$ of $X$. We now use induction on
$|U|$, the case $U=\varnothing$ being trivial; see Figure~\ref{fig:lift}.

Set $A=\hull{U,X}$ and $Q=\hull{U,Y}$. Let $E$ be the facet of $A$ that meets $X$
in the ridge $F$, let $H$ be its hyperplane, and let $H^+$ be the side of $H$ that
contains $A$. As $p$ sees $F$ in $L$, it lies strictly on the other side. Hence
$Q$ arises from $Q\cap H^+$ by attaching the pyramid $\hull{p,E'}$ along the
section $E'=Q\cap H$, and it remains to grow $A$ into $Q\cap H^+$.

As $Y=X\cup\hull{F,p}$, we have $Q\cap H^+=A\cup B$, where $B=\hull{U,E'}$ is the
part of $\hull{U,F,p}$ in $H^+$. Moreover, $A\cap B=\hull{U,F}$: an affine function
that is nonpositive on $\hull{U,F}$, but positive somewhere on $A\cap B$, is
positive at $p$ and at some $x\in X$, which is absurd as $[x,p]$ meets $F$. Now,
$E$ is spanned by $F$ and $U\cap H$, so that $U'=U\setminus H$ is smaller than $U$,
and
\[
 A\cap B=\hull{U',E}\ \subseteq\ \hull{U',E'}=B.
\]
By induction, the former grows into the latter. Gluing $A$ to this chain (Lemma \ref{lem:glue}), we grow
$A$ into $A\cup B$, as desired.
\end{proof}

\begin{proof}[Proof of Theorem~\ref{thm:main}]
It suffices to add a single point $p\notin P$ to a polytope $P$. This is elementary
if $p\notin\aff P$, and otherwise, we may assume that $\dim P=d$ by induction. Let
$F$ be a facet of $P$ that $p$ sees, let $L$ be its hyperplane, let $U$ be the set
of vertices of $P$ outside of $F$, and set $S=\hull{P,p}\cap L$. By
Lemma~\ref{lem:lift}, $P=\hull{U,F}$ grows into $\hull{U,S}$. Now attach the pyramid
$\hull{p,S}$ along $S$ to obtain $\hull{P,p}$.

All vertices that appear are vertices of $Y$, or of sections of polytopes over
$\mathbbm{k}$ by hyperplanes over $\mathbbm{k}$, and are hence defined over
$\mathbbm{k}$.
\end{proof}

\section{Gubeladze's nilpotence conjecture}\label{sec:pro-dilation}

Let $\RR$ be a commutative regular Noetherian ring, and fix a sequence $\mathbf
c=(c_j)_{j\ge1}$ of integers $c_j\ge2$. For $c\ge1$, the \defn{dilation} $\theta_c$ of a
monoid algebra $\RR[M]$ fixes $\RR$ and sends $\chi^m$ to $\chi^{cm}$.

\begin{theorem}\label{thm:nil}
Let $M$ be a submonoid of a torsion-free abelian group, without nontrivial units. Then,
for every $n\in\mathbb Z$, the natural map is an isomorphism
\[
 K_n(\RR)\ \xrightarrow{\ \cong\ }\
 \varinjlim_{\theta_{c_j}^*} K_n(\RR[M]).
\]
\end{theorem}

In other words, finitely many of these dilations kill every class modulo $K_n(\RR)$.
This was conjectured by Gubeladze \cite{gubhigher,gubnil}, and proved in this generality
by Corti\~nas, Haesemeyer, Walker and Weibel \cite[Theorem~0.1(a)]{chwwmixed}. We give
another proof, using pro-descent. For a scheme $X$ with compatible dilations, let
$K^{\mathbf c}(X)$ be the homotopy colimit of the nonconnective $K$-theory of perfect
complexes on $X$ along the $\theta_{c_j}^*$.

\begin{lemma}\label{lem:pro-monomial}
Consider a proper map $p:X'\to X$ of Noetherian schemes with compatible dilations that
is an isomorphism over $X\setminus Y$. Assume that $Y=V(\IR)$, where the ideal sheaf
$\IR$ is locally generated by monomials that $\theta_c^*$ sends to their $c$-th powers.
Then $K^{\mathbf c}$ takes the square on $X$, $X'$, $Y$ and $X'\times_XY$ to a homotopy
cartesian square.
\end{lemma}
\begin{proof}
Let $T_s$ be the total fiber of the $K$-theory square with $Y$ replaced by
$Y_s=V(\IR^s)$. By a theorem of Kerz, Strunk and Tamme \cite[Theorem~A]{kst}, the
pro-group $\{\pi_nT_s\}_s$ vanishes for every $n$, and so does the restriction
$\pi_nT_s\to\pi_nT_1$ for $s$ large. But for $d\ge s$ we have
$\theta_d^*\IR\cdot\mathcal O_X\subseteq \IR^d\subseteq \IR^s$, so that $\theta_d$ maps
$Y_s$ into $Y_1$, and similarly over $X'$. Hence $\theta_d^*$ on $T_1$ factors as
\[
 T_1\xrightarrow{\ \theta_d^*\ }T_s\xrightarrow{\ \rm restriction\ }T_1,
\]
and vanishes on $\pi_n$. The claim follows, as the products along every tail of $\mathbf
c$ eventually exceed $s$, and filtered homotopy colimits commute with finite homotopy
limits of spectra.
\end{proof}

\subsection{Homotopy invariance after dilation}
Consider now a finite union $X$ of reduced orbit closures in a separated split toric
$\RR$-scheme of finite type, for instance the whole scheme. We allow nonnormal charts
$\operatorname{Spec}\RR[P]$, for finitely generated submonoids $P$ of lattices; the
orbit closure of a face $F$ is then $\operatorname{Spec}\RR[F]$, cut out by the
monomials outside of $F$.

\begin{proposition}\label{prop:homotopy}
The projection induces an equivalence
\begin{equation}\label{eq:pro-homotopy}
 K^{\mathbf c}(X)\ \xrightarrow{\ \simeq\ }\
 K^{\mathbf c}(X\times_\RR\mathbb A^1_\RR),\qquad\text{where }\theta_c^*(t)=t^c.
\end{equation}
\end{proposition}
\begin{proof}
Observe first that dilated $K$-theory does not see monomial nilpotents: if $Z$ is cut
out by a monomial ideal $\JR$ on these charts, then $K^{\mathbf c}(Z)\simeq K^{\mathbf
c}(Z_{\rm red})$, and similarly for $Z\times\mathbb A^1$. Indeed, as $\RR$ is reduced,
$\sqrt{\JR}$ is the intersection of the face ideals containing $\JR$, and generated by
finitely many monomials. Then $\theta_d^*(\sqrt{\JR})\subseteq \JR$ for $d$ large, and
$\theta_d:Z\to Z$ factors through $Z_{\rm red}$.

We now use induction on the maximal dimension of the orbits over $\RR$. If it is zero,
then $X$ is empty or a finite disjoint union of copies of $\operatorname{Spec}\RR$, and
we are done by homotopy invariance for regular rings \cite{quillen}. In general, resolve
each maximal orbit closure: saturate its monoids in their group completions, which is a
finite operation, and take a smooth subdivision of the fan by projective star
subdivisions \cite[Example~10.3 and Theorem~11.1]{toriccdh}. The disjoint union $p:X'\to
X$ of these resolutions is proper, and an isomorphism over the union of the dense tori.
The reduced complement $Y$ of the latter, and the reduction of $E=X'\times_XY$, consist
of smaller orbits. The projection is therefore an equivalence at $X'$ by regularity
\cite[\S\S6--7]{quillen}, at $Y$ by induction, and at $E$ by induction and the above.
Now apply Lemma~\ref{lem:pro-monomial} to $p$ and to $p\times\mathbb A^1$.
\end{proof}

\begin{proof}[Proof of Theorem~\ref{thm:nil}]
As $K$-theory commutes with filtered colimits of rings, we may assume that $M$ is
finitely generated. Its cone is then pointed, and there is an integral linear form $h$
positive on $M\setminus\{0\}$. Consider the map
\[
 \RR[M]\longrightarrow \RR[M][t],\qquad
 \chi^m\longmapsto\chi^m t^{h(m)},
\]
which commutes with dilations. The evaluations at $t=0$ and $t=1$ agree on dilated
$K$-theory, as both are inverse to \eqref{eq:pro-homotopy}. Composing with the map
above, we see that the identity of $K^{\mathbf c}(\RR[M])$ is the augmentation followed
by the inclusion of $\RR$.
\end{proof}

\begin{corollary}\label{cor:cofiber}
Consider a step $P\el Q$ of a rational chain as in Theorem~\ref{thm:main}, with $\dim
P=\dim Q$, and let $M\subset N$ be the saturated monoids of the cones over $P$ and $Q$.
Then every homotopy class of the cofiber of $K(\RR[M])\to K(\RR[N])$ dies under some
$c_1\cdots c_j$.
\end{corollary}
\begin{proof}
This is immediate from Theorem~\ref{thm:nil}, as both sides are $K(\RR)$ after dilation.
\end{proof}

Notice that $\operatorname{Spec}\RR[N]\to\operatorname{Spec}\RR[M]$ need not be proper:
the proper maps that pro-descent requires are supplied by the resolutions.

\section{The contribution of one cut}\label{sec:cut}

Consider a lattice $L$ and a field $\mathbbm{k}$. For a full-dimensional, pointed,
rational polyhedral cone $C\subset L_{\mathbb R}$, set $\AR_C=\mathbbm{k}[C\cap L]$ and
$X_C=\operatorname{Spec}\AR_C$, and let $\widetilde K_n(\AR_C)$ be the kernel of the
augmentation, which kills all nonconstant monomials.

\subsection{Support on the crossed facet}
Suppose that adjoining a rational ray to $C$ gives a cone $C'\supset C$ that crosses
exactly one facet $F$ of $C$, with primitive inward normal $\ell$, and let
$D=V(\chi^a\mid a\in C\cap L,\ \ell(a)>0)$ be the corresponding divisor of $X_C$. For
such $a$ and any $b\in C'\cap L$, we have $b+ja\in C$ for $j\gg0$, as only $\ell\ge0$
can fail at $b$. Hence $(\AR_C)_{\chi^a}=(\AR_{C'})_{\chi^a}$, and the map $f:X_{C'}\to
X_C$ is an isomorphism over $X_C\setminus D$.

Let $K_D(X)$ be the $K$-theory of perfect complexes acyclic on $X\setminus D$. The
localization sequences \cite[Theorem~7.4]{tt} for $X_C$ and $X_{C'}$ have the same term
on the open complement, and taking cofibers gives a dilation-equivariant equivalence
\begin{equation}\label{eq:cut-support}
 \operatorname{cofib}\bigl(K(\AR_C)\to K(\AR_{C'})\bigr)
 \simeq
 \operatorname{cofib}\bigl(K_D(X_C)\to K_{f^{-1}D}(X_{C'})\bigr).
\end{equation}
To replace the right-hand side by the $K$-theory of the closed subschemes themselves,
one would need d\'evissage.

\subsection{The finite filtration}\label{subsec:filtration}
Let $C\neq0$, and complete a primitive interior point $v$ of $C$ to a lattice basis
$v,e_2,\ldots,e_r$. For $N\gg0$, the vectors $v,e_2+Nv,\ldots,e_r+Nv$ span a unimodular
cone $C_0\subseteq C$. Slicing at height one for a rational linear form positive on
$C\setminus\{0\}$, and coning off the chain of Theorem~\ref{thm:main}, we obtain
\[
 C_0\subset C_1\subset\cdots\subset C_s=C,
\]
where every step crosses a single facet.

Set $\AR_j=\AR_{C_j}$, $E_j=\operatorname{cofib}(K(\AR_{j-1})\to K(\AR_j))$, and
$F_j=\operatorname{im}(\widetilde K_n(\AR_j)\to\widetilde K_n(\AR_s))$. As $\AR_0$ is a
polynomial ring, $\widetilde K_n(\AR_0)=0$ by homotopy invariance and the vanishing of
negative $K$-groups for regular rings \cite[\S\S6--7]{quillen}. We obtain a filtration
\[
 0=F_0\subseteq F_1\subseteq\cdots\subseteq F_s=\widetilde K_n(\AR_s),
\]
compatible with dilations, where $F_j/F_{j-1}$ is a quotient of
$\operatorname{coker}(K_n(\AR_{j-1})\to K_n(\AR_j))\subseteq\pi_nE_j$. By
Corollary~\ref{cor:cofiber}, dilations move every class down this filtration, one cut at
a time. At the level of spectra, the tower $\operatorname{cofib}(K(\AR_0)\to K(\AR_j))$
has successive cofibers $E_j$.

\subsection{A uniform bound in degree one}
How large does a dilation have to be to kill all reduced classes? In degree one, we have
an answer. For a cone $C$ of positive dimension, set $H(C)=\max_{G,\rho}\ell_G(v_\rho)$,
where $\ell_G$ is the primitive inward normal of a facet $G$, and $v_\rho$ is the
primitive generator of a ray $\rho$.

\begin{proposition}\label{prop:height}
Let $\BR=\Q[C\cap L]$. Then $\theta_d^*$ vanishes on $\widetilde K_1(\BR)$ for every
$d\ge H(C)$. Moreover, given an inclusion of two such cones in the same lattice, the
bound for the larger cone also kills $\pi_1$ of the cut cofiber.
\end{proposition}
\begin{proof}
Let $\widetilde\Omega^1_{\BR}$ be the module of Danilov differentials over $\Q$. Then
\begin{equation}\label{eq:danilov}
 \widetilde K_1(\BR)\cong
 \operatorname{coker}(\Omega^1_{\BR}\to\widetilde\Omega^1_{\BR}).
\end{equation}
Indeed, the positive grading gives $KH(\BR)\simeq K(\Q)$, and in degrees zero and one,
the maps from cyclic homology to its cdh version are the identity of $\BR$ and the
natural map $\Omega^1_{\BR}/\mathrm d\BR\to\widetilde\Omega^1_{\BR}/\mathrm d\BR$
\cite[Proposition~5.2]{chwwtoric}. The comparison sequences then identify the cokernel
of the latter with the kernel of $K_1(\BR)\to KH_1(\BR)$ \cite[Definition~5.4,
Theorem~5.5 and Proposition~5.6]{chwwtoric}.

Consider now $m\in C\cap L$ with minimal face $F$. The Danilov differentials of degree
$m$ are spanned by the $\chi^m\,\mathrm d\log\chi^{v_\rho}$ with $\rho\subseteq F$
\cite[(3.3)--(3.4)]{chwwtoric}, and vanish for $m=0$. It suffices to show that
$dm-v_\rho\in C\cap L$, as then their pullbacks
\[
 \theta_d^*\bigl(\chi^m\,\mathrm d\log\chi^{v_\rho}\bigr)
 =d\,\chi^{dm-v_\rho}\,\mathrm d\chi^{v_\rho}
\]
are ordinary differentials. So consider a facet $G$. If $\ell_G(m)=0$, then
$\rho\subseteq F\subseteq G$, and $\ell_G(v_\rho)=0$. Otherwise, $\ell_G(m)\ge1$, and
$d\,\ell_G(m)\ge H(C)\ge\ell_G(v_\rho)$, as desired.

Finally, $K_0$ of a cone algebra is $\mathbb Z$, via the rank
\cite[Proposition~5.7]{chwwtoric}. Hence $\pi_1$ of the cut cofiber is the cokernel on
$K_1$, a quotient of the reduced group of the larger cone.
\end{proof}

\subsection{An exact dilation threshold}
\begin{figure}[tbp]
\centering
\begin{tikzpicture}[x=1.28cm,y=.44cm,font=\small]
  \fill[black!8] (0,0)--(2,0)--(0,3)--cycle;
  \fill[black!22] (0,0)--(0,3)--(-2,6)--cycle;
  \draw[semithick] (2,0)--(0,0)--(-2,6);
  \draw[thick] (0,0)--(0,3);
  \draw[densely dashed] (-2,6)--(2,0);
  \draw[fill=white] (0,1) circle (1.8pt);
  \fill (1,0) circle (1.7pt) (-1,3) circle (1.7pt);
  \node[below] at (1,0) {$x$};
  \node[right] at (0,1) {$z$};
  \node[left] at (-1,3) {$y$};
  \node[right] at (.25,3.6) {$3i+2j=6$};
\end{tikzpicture}
\caption{The cut for $r=3$ in the exponent lattice. The old cone lies between
the $x$- and $z$-rays, and adjoining the $y$-ray adds the darker sector. On the
dashed section, an interval grows by extending one endpoint.}
\label{fig:cut}
\end{figure}
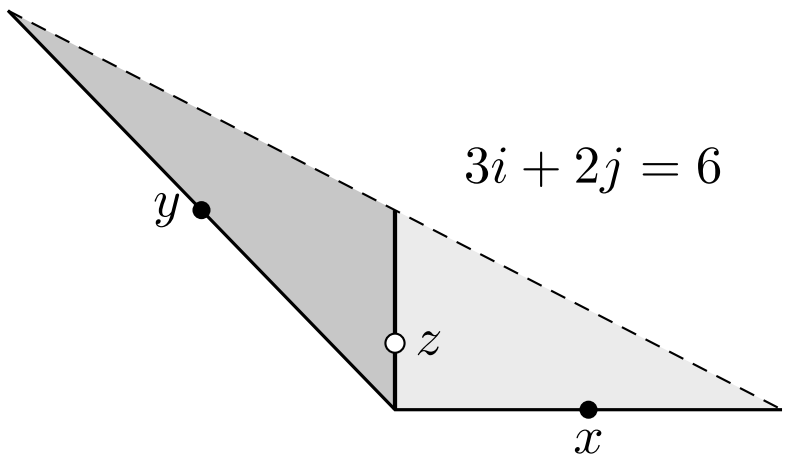

Is this bound sharp? It is, already for cuts of intervals. Consider $L=\mathbb Z^2$,
$a=(1,0)$, $b=(0,1)$ and $e=(-1,r)$ with $r\ge2$. Adjoining $e$ to the unimodular cone
on $a$ and $b$ crosses the facet spanned by $b$, and gives the cone cut out by $j\ge0$
and $ri+j\ge0$. Its lattice points are $ia+jb$ for $i\ge0$ and $(-i)e+(j+ri)b$ for
$i<0$, so that the cut is
\[
 \AR=\mathbbm{k}[x,z]\ \subset\
 \BR_r=\mathbbm{k}[x,y,z]/(xy-z^r),\qquad
 x=\chi^a,\quad z=\chi^b,\quad y=\chi^e.
\]
Here, $D=V(x)$ and $f^{-1}D=\operatorname{Spec}\mathbbm{k}[y,z]/(z^r)$; see
Figure~\ref{fig:cut} for $r=3$.

As $\AR$ is a polynomial ring, the cut cofiber is the reduced $K$-theory of $\BR_r$.
Take $\mathbbm{k}=\Q$, and let $\eta_r$ be the class of $z\,\mathrm d\log x$ under
\eqref{eq:danilov}. We claim that, for $d\ge1$,
\begin{equation}\label{eq:cut-threshold}
 \theta_d^*\eta_r=0\quad\Longleftrightarrow\quad d\ge r.
\end{equation}
The pullback of $z\,\mathrm d\log x$ is $d\, z^d\,\mathrm d\log x$, of degree $db$,
where the ordinary differentials are spanned by the $\chi^{db-u}\,\mathrm d\chi^u$ with
$u$ and $db-u$ in the monoid. If $d<r$, neither has negative first coordinate, as its
second coordinate would then be at least $r$. Both first coordinates therefore vanish,
and the only ordinary direction is that of $b$, while $\mathrm d\log x$ has direction
$a$. If $d\ge r$, the pullback is the ordinary differential $d\,z^{d-r}y\,\mathrm dx$.

The facet normals $(0,1)$, $(r,1)$ and the ray generators $a$, $e$ give $H(C)=r$, and
\eqref{eq:cut-threshold} attains the bound of Proposition~\ref{prop:height}. In
particular, for fixed $c\ge2$, the first vanishing iterate is $\min\{j\ge1:c^j\ge r\}$,
unbounded even for cuts of length one.

Over any field and in every degree, $\theta_d$ kills the reduced group whenever $r\mid
d$, as it then factors through the polynomial ring $\mathbbm{k}[s,t]$, by the augmented
maps $(x,y,z)\mapsto(s^r,t^r,st)$ and $(s,t)\mapsto(x^{d/r},y^{d/r})$. Notice, however,
that this is a global phenomenon: on the open set $z\ne0$, which contains the generic
point of $D$, the cut becomes
$\mathbbm{k}[z^{\pm1},x]\subset\mathbbm{k}[z^{\pm1},x^{\pm1}]$. The class of $x$ then
has infinite order in the cokernel on $K_1$, by the $x$-order of the determinant, and
$\theta_d$ merely multiplies it by $d$.

\section{Geometric applications}\label{sec:applications}

\subsection{Valuations from pyramids}
Fix a subfield $\mathbbm{k}\subseteq\R$. The \defn{universal valuation group} is
generated by the classes $[P]$ of nonempty $\mathbbm{k}$-polytopes in $\R^d$, subject to
the relations
\[
 [A\cup B]-[A]=[B]-[A\cap B]\qquad(A\cup B\text{ convex}).
\]
Valuations with values in an abelian group are the homomorphisms from this group, and
translation invariance amounts to a further quotient \cite[\S3]{mixedvals}.

\begin{proposition}\label{prop:presentation}
The universal valuation group is presented by the relations of the elementary
attachments,
\[
 [P^+]-[P]=[\hull{F,q}]-[F],\qquad P\el P^+=\hull{P,q}\text{ with base }F.
\]
\end{proposition}
\begin{proof}
Every attachment gives a valuation relation. Conversely, consider $A$ and $B$ with
convex union. Then $I=A\cap B$ is a $\mathbbm{k}$-polytope, nonempty by connectedness,
and we may grow $I=P_0\el\cdots\el P_s=B$. By Lemma~\ref{lem:glue}, the chain $A=A\cup
P_0\el\cdots\el A\cup P_s=A\cup B$ has the same pyramids and bases, and by the
attachment relations the same increments. Summing up, we obtain $[A\cup B]-[A]=[B]-[I]$.
\end{proof}

\begin{proposition}\label{prop:valuations}
A valuation $v$ with values in a partially ordered abelian group is monotone under
inclusion if and only if
\begin{equation}\label{eq:pyramidtest}
 v(\hull{F,q})\ge v(F)
\end{equation}
for every nonempty $\mathbbm{k}$-polytope $F$ and every $\mathbbm{k}$-point $q\notin\aff
F$.
\end{proposition}
\begin{proof}
Necessity is clear. Conversely, consider $X\subseteq Y$, and a chain from $X$ to $Y$
with pyramids $D_i$ over the bases $F_i$. Then
\[
 Y\setminus X=\bigsqcup_i(D_i\setminus F_i),\qquad
 v(Y)-v(X)=\sum_i\bigl(v(D_i)-v(F_i)\bigr)\ge0 .\qedhere
\]
\end{proof}
If one includes $v(\varnothing)=0$, one also has to test $v(\{x\})\ge0$. In the
universal group, the same sum shows that the pyramid differences generate the monoid of
inclusion differences. Hence their images generate the translation-invariant monotone
cone \cite[\S3]{mixedvals}, together with the point classes if one allows inclusions of
the empty polytope.

\subsection{Extending a prescribed triangulation}
\begin{corollary}\label{cor:triang}
Consider polytopes $X\subseteq Y$. Every geometric triangulation $\mathcal T_0$ of $X$
extends to a triangulation $\mathcal T$ of $Y$ such that:
\begin{enumerate}
\item $\mathcal T$ arises from $\mathcal T_0$ along a pyramidal chain, each step coning
the triangulation of the base to the new apex;
\item $\mathcal T_0$ is an induced subcomplex of $\mathcal T$, and both have the same
minimal nonfaces of cardinality at least three. In particular, if $\mathcal T_0$ is
flag, then so is $\mathcal T$;
\item if $\mathcal T_0$ is regular, then so is $\mathcal T$, with heights extending the
prescribed ones.
\end{enumerate}
If all data are rational, then $\mathcal T$ and its heights can be chosen rational.
\end{corollary}

\begin{proof}
Consider one step of a chain from Theorem~\ref{thm:main}, with old triangulation $T$,
base $F$ and apex $q$. As $F$ is a face of the old polytope, $T|_F$ is an induced
subcomplex of $T$, and $T'=T\cup(q\ast T|_F)$ triangulates the new polytope, with $T$ as
an induced subcomplex. Its new minimal nonfaces are the pairs $\{q,v\}$ with $v$ a
vertex of $T$ outside of $F$; in terms of Stanley--Reisner ideals
\cite[Definition~1.6]{monomials},
\[
 \IR_{T'}=\IR_T+(x_qx_v\mid v\notin F).
\]
Iterating, we obtain (1) and (2).

For (3), consider heights that induce $T$. If the step raises the dimension, any height
at $q$ will do. Otherwise, let $\ell_\sigma$ interpolate the heights on a maximal
simplex $\sigma$ of $T$, and give $q$ a height $H>\max_\sigma\ell_\sigma(q)$, which
keeps all old simplices in the lower hull. Now, let $h$ be an affine function that
vanishes on $F$ and is positive on the rest of the old polytope, let $\tau$ be a maximal
simplex of $T|_F$, and let $\sigma$ be the maximal simplex of $T$ containing it. Then
\[
 \ell_\sigma+\frac{H-\ell_\sigma(q)}{h(q)}\,h
\]
takes the prescribed values on the vertices of $q\ast\tau$, and lies strictly below the
heights at all others, as the correction term vanishes on $F$ and is negative off $F$.
Hence $q\ast\tau$ is a lower face, as desired.
\end{proof}

Ordinary placing, which cones over all visible facets at once, also extends $\mathcal
T_0$ and its heights, without auxiliary vertices \cite[Lemma~4.3.2]{triangulations}. For
flagness, however, these can be necessary: for $X=\hull{0,e_1,e_2}$ and
$Y=\hull{-e_1-e_2,e_1,e_2}$, the only triangulation of $Y$ on these four vertices that
uses the origin has the three outer vertices as a minimal nonface.

\subsection{Pyramidal exhaustions}
Gubeladze asks whether pyramidal extensions starting from the origin exhaust the open
unit ball in dimension at least four \cite[\S4]{normal}. They do, and more is true.

\begin{corollary}\label{cor:exhaust}
Let $\Omega\subseteq\R^d$ be a nonempty open convex set, where $d\ge1$. Every rational
polytope $P\subset\Omega$ is the start of a sequence of rational polytopes $P=P_0\el
P_1\el\cdots$ with $\bigcup_i P_i=\Omega$.
\end{corollary}
\begin{proof}
Enumerate $\Omega\cap\Q^d=\{a_1,a_2,\ldots\}$, and concatenate the rational chains
between the successive polytopes $Q_j=\hull{P,a_1,\ldots,a_j}$. These cover $\Omega$ by
density, and the sequence is infinite, as $\Omega$ is not compact.
\end{proof}

\section{Hochster's theorem}\label{sec:hochster}

\begin{theorem}[Hochster {\cite{hochster}}]\label{thm:hochster}
If $S$ is a finitely generated normal submonoid of a lattice and $\mathbbm{k}$ is a
field, then $\mathbbm{k}[S]$ is Cohen--Macaulay.
\end{theorem}

Bruns, Koch and R\"omer deduce this by degenerating to a regular unimodular
triangulation \cite[Corollary~3.9]{toricfaces}. We instead degenerate along one facet at
a time, so that the only new piece at each step is a pyramid over a base of smaller
dimension.

\begin{proof}
Set $L=\operatorname{gp}(S)$ and $C=\mathbb R_{\ge0}S$, so that $S=C\cap L$ by
normality. Splitting off the units, which only adds Laurent variables, we may assume
that $C$ is pointed.

For a rational cone $E\subseteq C$, set $\AR_E=\mathbbm{k}[E\cap L]$. We use induction
on $r=\dim C$, the case $r=0$ being trivial. The chain of cuts from
Section~\ref{subsec:filtration} starts at a unimodular cone, whose algebra is
polynomial. Consider a single step $P\subset Q=P\cup D$, where $D=F+\mathbb R_{\ge0}v$
is the cap over the crossed facet $F=P\cap D$, and $v$ is the primitive generator of the
new ray. We assume that $\AR_P$ is Cohen--Macaulay, and know that $\AR_F$ is, by
induction on the dimension.

\topic{The cap.}
Let $L_F=L\cap\operatorname{span}_{\mathbb R}F$. The sublattice $L_0=L_F\oplus\mathbb Z
v$ has finite index $e$ in $L$, and in the lattice $L'=e^{-1}L_0\supseteq L$, the cap
splits:
\[
 D\cap L'=e^{-1}(F\cap L_F)\ \oplus\ \mathbb N(v/e).
\]
Hence $\BR=\mathbbm{k}[D\cap L']$ is isomorphic to $\AR_F[z]$, and therefore
Cohen--Macaulay. But $\BR$ is finite over $\AR_D$, as $eL'\subseteq L$, and contains it
as a direct summand (project to the trivial class of the $L'/L$-grading). The local
cohomology of $\AR_D$ at its graded maximal ideal is therefore a summand of that of
$\BR$, and $\AR_D$ is Cohen--Macaulay as well.

\topic{The cut.}
Choose an integral linear form $\ell$ vanishing on $F$ and positive on $P\setminus F$,
set $w(m)=\max(0,-\ell(m))$ for $m\in Q\cap L$, and consider
\[
 \AR_w=\bigoplus_{m\in Q\cap L}\mathbbm{k}[t]\,b_m
    \ \subseteq\ \AR_Q[t],\qquad b_m=t^{w(m)}\chi^m .
\]
This is an algebra: we have
\[
 b_m b_n=t^{w(m)+w(n)-w(m+n)}b_{m+n},
\]
and the exponent is nonnegative because $w$ is convex. It is free over $\mathbbm{k}[t]$,
and finitely generated because $w$ is linear on $P$ and on $D$. At $t=1$, we recover
$\AR_Q$. At $t=0$, we lose precisely the products of monomials on opposite open sides of
the wall, so that the special fiber is $\TR=\AR_P\times_{\AR_F}\AR_D$, where both maps
to $\AR_F$ kill the monomials outside of $F$. In the exact sequence
\[
 0\longrightarrow \TR\longrightarrow \AR_P\oplus \AR_D
   \xrightarrow{\ (a,b)\mapsto a|_F-b|_F\ } \AR_F\longrightarrow0,
\]
the middle term has depth $r$ at the graded maximal ideal of $\TR$, and the last one has
depth $r-1$. By the depth lemma \cite[Proposition~1.2.9]{cmrings}, $\TR$ has depth
$r=\dim \TR$.

Finally, grade $\AR_w$ by $\deg(t^j\chi^m)=j+h(m)$, where $h$ is integral and positive
on $Q\setminus\{0\}$. As the quotient $\TR$ by the homogeneous nonzerodivisor $t$ is
Cohen--Macaulay, so is $\AR_w$ at its graded maximal ideal, and hence everywhere
\cite[2.1.27]{cmrings}. Dividing by the nonzerodivisor $t-1$, we conclude that $\AR_Q$
is Cohen--Macaulay, as desired.
\end{proof}

\section{Anderson's conjecture}\label{sec:anderson}
Anderson conjectured that the theorem of Quillen and Suslin on projective modules
extends from polynomial rings to normal monoid algebras \cite{anderson}. This was proved
by Gubeladze \cite{gubanderson}, see also \cite{swan}, using pyramidal descent, which
transfers projective modules from $Q$ to $P$ if $P\el Q$. Without finite growth, he had
to alternate descents with enlargements; with it, as he observed, one can descend to a
polynomial ring directly \cite[\S1]{growth}. We do so here, and moreover replace his
descent by a geometric argument, which gives a new proof of the conjecture. As this
argument only uses that a single ray is added, we also obtain a second proof,
independent of Theorem~\ref{thm:main}.

\begin{theorem}[Gubeladze {\cite{gubanderson}}]\label{thm:anderson}
Let $\RR$ be a principal ideal domain, and let $S$ be a finitely generated normal
submonoid of a lattice. If $S$ has no nontrivial units, then finitely generated
projective $\RR[S]$-modules are free.
\end{theorem}

\begin{proof}
Set $\AR_C=\RR[C\cap L]$ for a full-dimensional, pointed, rational cone $C\subset
L_{\mathbb R}$. We show that finitely generated projective $\AR_C$-modules are free,
using induction on $r=\dim C$ for all $\RR$ simultaneously; the case $r=0$ is clear. The
chain of cuts from Section~\ref{subsec:filtration} starts at a unimodular cone, whose
algebra is a polynomial ring, and there the claim is the theorem of Quillen and Suslin
\cite{quillenserre,suslin}. Consider a single step $P\subset Q=P+\R_{\ge0}v$, where
$v\in L$ is primitive and not in $P$, and a finitely generated projective
$\AR_Q$-module $E$. It suffices to show that $E$ is extended from $\AR_P$.

\topic{The boundary.}
For a union $K$ of faces of $C$, let $\AR_K$ be the quotient of $\AR_C$ by the monomials
outside of $K$. Observe first that every matrix in $\GL_n(\AR_K)$ lifts to
$\GL_n(\AR_C)$. Indeed, for a face $G$, the quotient $\AR_G$ is also a subalgebra of
$\AR_C$. Now go through the faces of $K$, and each time divide by the restriction of the
matrix to the current face, considered as a matrix over $\AR_C$. This keeps it trivial
on the previous faces, and in the end, it is trivial on all of $K$.

In particular, bases of free modules lift from $\AR_K$ to $\AR_C$. Moreover, finitely
generated projective $\AR_C$-modules are free over $\AR_{\partial C}$: they are free
over the facets by induction, and we can match the bases one facet at a time.

\topic{The blow-up.}
Set $y=\chi^v$ and $Q'=P+\R_{\le0}v$. The schemes $X_Q=\operatorname{Spec}\AR_Q$ and
$X_{Q'}$ share the open set where $y$ is invertible, and glue to a toric scheme $\bar X$
with a map $\pi$ to $X_P$. In terms of fans, we cut the dual cone of $P$ along the
hyperplane orthogonal to $v$, so that $\pi$ is proper; it is the normalized blow-up of
$X_P$ in $(\chi^a,\chi^b)$, where $v=a-b$ with $a,b\in P\cap L$. Let $\partial\bar X$ be
the complement of the dense torus. Its ideal sheaf $\IR$ is spanned by the monomials in
the interior of $Q$ and $Q'$, respectively.

Consider now a basis $e$ of $E$ over $\AR_{\partial Q}$. Inverting all monic polynomials
turns $\RR[y]$, whose prime ideals of height two contain monic polynomials, into another
principal ideal domain $\RR'$. It turns $\AR_Q$ into the $\RR'$-algebra of the cone
$(Q+\R v)/\R v$, which is pointed and of dimension $r-1$, and $\AR_{\partial Q}$ into
that of its boundary. By induction, $E$ becomes free, with a basis that lifts $e$. This
basis exists already after inverting a single monic polynomial, that is, in a punctured
neighborhood of the locus $y=\infty$ in $\bar X$. Using it, we extend $E$ by a trivial
bundle to a vector bundle $\bar E$ on $\bar X$, and $e$ to a basis $\bar e$ of $\bar E$
over $\partial\bar X$.

\topic{Lifting the basis.}
We claim that $\bar e$ lifts to global sections of $\bar E$. The obstruction lies in
$M=H^1(\bar X,\IR\bar E)$, a finitely generated $\AR_P$-module as $\pi$ is proper. Let
$g$ be a lattice point in the interior of $P$. It suffices to show that $M=\chi^gM$:
then some $a\in1+\chi^g\AR_P$ annihilates $M$ by Nakayama's lemma, and as $a\bar e=\bar
e$, the obstruction vanishes.

For $c\ge0$, let $\JR_c\subseteq\IR$ be spanned by the monomials in $cg+\inter Q$ and
$cg+\inter Q'$, respectively. As $\inter Q$ and $\inter Q'$ cover the interior of $P+\R
v$, we have $H^1(\bar X,\JR_c)=0$. Now, let the integer $k$ be at least the value at $g$
of every primitive facet normal of $Q$ and $Q'$. Then the lattice points of $\inter Q$
lie in $\frac1kg+Q$, and similarly for $Q'$, so that $\IR\JR_c\subseteq\JR_{c+1/k}$. The
quotients of the filtration
\[
 \IR=\JR_0\supseteq\JR_{1/k}\supseteq\cdots\supseteq\JR_1=\chi^g\IR
\]
therefore live on $\partial\bar X$, where $\bar E$ is trivial. They have no $H^1$
either, as $H^1$ is right exact on a union of two affine charts. Hence $H^1(\bar
X,\chi^g\IR\bar E)\to H^1(\bar X,\IR\bar E)$ is surjective, that is, $M=\chi^gM$.

\topic{The descent.}
The lifted sections form a basis of $\bar E$ near $\partial\bar X=\pi^{-1}(\partial
X_P)$, and as $\pi$ is proper, over the preimage of a neighborhood of $\partial X_P$.
Outside of $\partial X_P$, the map $\pi$ is an isomorphism. Hence $\bar E$ is the
pullback of a vector bundle on $X_P$. Restricting to $X_Q$, we see that $E$ is extended
from $\AR_P$.
\end{proof}

\topic{A second proof.}
The descent above works whenever $Q$ is generated by $P$ and a single ray, elementary
or not. We can therefore do without the chain of cuts: start at a unimodular cone
$C_0\subseteq C$, and adjoin the primitive generators $v_1,\ldots,v_s$ of the rays of
$C$ one at a time,
\[
 C_0\subseteq C_1\subseteq\cdots\subseteq C_s=C,\qquad C_j=C_{j-1}+\R_{\ge0}v_j .
\]
Descending from $C_s$ to $C_0$, and skipping the steps with $C_j=C_{j-1}$, we conclude
as before. This uses neither Theorem~\ref{thm:main} nor pyramidal descent.

The seminormal case, also due to Gubeladze, follows as well: a seminormal monoid
and its normalization have the same interior, and we can match bases along the boundary
as above.

\textbf{Acknowledgements} We thank Joseph Gubeladze and Semyon Alesker for their remarks on a preliminary version of this paper. An open source model for picture enhancement (ESRGAN from UpscalerJS) was used to enhance the picture of the pyramides east of Fayoum on the first page.

\textbf{AI declaration}
The authors used LLMs to help prepare the TikZ figure, streamline the
argument for Anderson's conjecture, and identify the application to
Hochster's theorem.

\appendix
\section{A bound on the number of attachments}\label{sec:length}
How long are these chains? Chasing the two inductions gives an explicit, if generous,
bound. For $m\ge1$, let $N_d(m)$ bound the number of attachments needed for nested
$d$-polytopes with at most $m$ vertices each; we may take $N_0(m)=0$ and $N_1(m)=2$. For
$d\ge2$, let $L_d(m,u)$ bound the number needed in Lemma~\ref{lem:lift}, where $X$ and
$Y$ have at most $m$ vertices each, and $|U|\le u$. Set $k=N_{d-1}(m)$ and
\begin{align*}
 L_d(m,0)&=k,\\
 L_d(m,u)&=k\bigl(1+L_d(m+k+u,u-1)\bigr)\qquad(u\ge1),\\
 N_d(m)&=m\bigl(1+L_d(2m,2m)\bigr).
\end{align*}
For the second line, the chain from $X$ to $Y$ has at most $k$ steps. In each of them,
the polytopes $E$ and $E'$ from the proof have at most $m+k+u$ vertices, as every vertex
of $E'$ comes from one of $\hull{U,F}$; we lift $E\grow E'$ past at most $u-1$ points,
and add one pyramid. For the last line, we add at most $m$ vertices, and each time, $F$
and $S$ in the proof of Theorem~\ref{thm:main} have at most $2m$ vertices. If $\dim
X<\dim Y=d$, we first add at most $d$ vertices to raise the dimension, which gives the
bound $d+N_d(m+d)$.
\end{document}